\documentclass[11pt]{amsart}
\usepackage[margin=1in]{geometry}
\usepackage[T1]{fontenc}
\usepackage{amsmath,amssymb,amsthm,mathtools}
\usepackage{booktabs}
\usepackage{tikz}
\usepackage{graphicx}
\usepackage{hyperref}

\newtheorem{theorem}{Theorem}[section]
\newtheorem{proposition}[theorem]{Proposition}
\newtheorem{lemma}[theorem]{Lemma}
\newtheorem{corollary}[theorem]{Corollary}
\theoremstyle{definition}
\newtheorem{definition}[theorem]{Definition}
\newtheorem{example}[theorem]{Example}
\theoremstyle{remark}
\newtheorem{remark}[theorem]{Remark}

\newcommand{\R}{\mathbb{R}}
\newcommand{\A}{\mathcal{A}}
\newcommand{\conv}{\operatorname{conv}}

\title{Polynomial systems with $\binom{n+k}{n}$ positive solutions}
\author{Fr\'ed\'eric Bihan}
\address{Laboratoire de Math\'ematiques, Universit\'e Savoie Mont Blanc, CNRS, 73376 Le Bourget-du-Lac Cedex, France}
\email{frederic.bihan@univ-smb.fr}
\date{\today}

\begin{document}

\begin{abstract}
For all positive integers $n$ and $k$, we construct systems of $n$ real polynomial equations in $n$ variables with the
same support of $n+k+1$ monomials, which have $\binom{n+k}{n}$ nondegenerate positive solutions. This is the best known
lower bound for the maximal number of positive solutions of such systems for all $n$ and $k$, except for $n=k=2$, and
it improves considerably the previous lower bounds, for instance from about $7^{n/2}$ to $\binom{2n}{n}$ when $k=n$.
We use Viro's patchworking method and construct mixed subdivisions with $\binom{n+k}{n}$ alternating fully mixed
cells, which are sums of segments joining consecutive points. We take heights depending linearly on the index of the points, so that the construction reduces to an
interpolation problem in one variable, which we solve by induction on the dimension. The resulting systems have a Vandermonde
exponent matrix, and their coefficient matrix is a Vandermonde matrix whose columns are multiplied by alternating
signs. Moreover, we show that these systems have exactly $\binom{n+k}{n}$ positive solutions.
\end{abstract}

\maketitle

\section{Introduction}

Positive solutions of systems of real polynomial equations, that is, solutions all coordinates of which are real and
positive, are central objects in real algebraic geometry. They are also ubiquitous in applications of mathematics,
where they often contain meaningful information, e.g. in robotics, optimization, algebraic statistics, or the study of
multistationarity in chemical reaction networks. The classical bounds on the number of solutions of a polynomial system
are not realistic in this context. Bézout's theorem bounds the number of complex solutions of a system of $n$ equations
of degree $d$ in $n$ variables by $d^n$, and the theorems of Kushnirenko and Bernstein \cite{Ku,Be75} bound the number
of solutions in $(\mathbb{C}^*)^n$ by the normalized (mixed) volume of the Newton polytopes. These bounds concern complex
solutions, and they can be very far from the number of positive solutions. It is therefore important, from a
theoretical point of view as well as for applications, to obtain realistic bounds on the number of positive solutions
which take into account the special structure of the system, such as its number of monomials.

As a particular case of more general bounds, Khovanskii \cite{Kh} proved that the number of nondegenerate positive solutions of a system of $n$ real
polynomial equations in $n$ variables involving $n+k+1$ monomials in total is bounded by a function of $n$ and $k$ only.
Here, nondegenerate means that the Jacobian matrix of the system is invertible at the solution. Let $\Xi_{n,k}$ denote
the maximal number of nondegenerate positive solutions of such a system. Finding sharp fewnomial bounds, that is,
determining $\Xi_{n,k}$, is a notably hard problem \cite{So11}, and the exact value of $\Xi_{n,k}$ is known only in very
few cases: one has $\Xi_{1,k}=k+1$, and $\Xi_{n,1}=n+1$ by \cite{B07}. To our knowledge, no other
value of $\Xi_{n,k}$ is known, even for $n=k=2$. The best known upper bound, due to Bihan and Sottile \cite{BS07}, is
$\frac{e^2+3}{4}\,2^{\binom k2}n^k$.

Constructing polynomial systems with many positive solutions, which gives lower bounds for $\Xi_{n,k}$, is a
notoriously difficult task. While upper bounds can be obtained by general methods, such as Khovanskii's theory of
fewnomials or Gale duality \cite{BS07}, lower bounds require explicit constructions of systems, and very few tools are
available for this purpose. Computer experiments are of little help, since systems
with many positive solutions seem to be rare: a system with randomly chosen coefficients usually has few positive
solutions. A first source of lower bounds is given by products of systems in disjoint sets of variables, which give
$\Xi_{n+n',k+k'}\ge\Xi_{n,k}\,\Xi_{n',k'}$ \cite[Proposition~2.1]{BSS}. Taking products of polynomials in one variable,
or of systems supported on circuits, one gets $\Xi_{n,k}\ge(\lfloor k/n\rfloor+1)^n$ and
$\Xi_{n,k}\ge(\lfloor n/k\rfloor+1)^k$, which improve the lower bound $\Xi_{n,k}\ge\lfloor(n+k)/k\rfloor^k$ obtained by
Bihan, Rojas and Sottile \cite{BRS07}. The main tool to go beyond products is Viro's patchworking method, which is one
of the roots of tropical geometry. It produces a polynomial system depending on a small positive parameter from a
regular subdivision of the convex hull of the exponent vectors, and the positive solutions of this system come from
some cells of the subdivision. In this way, Bihan, Santos and Spaenlehauer \cite{BSS} constructed systems whose
positive solutions come from large simplicial complexes contained in regular triangulations of cyclic polytopes. They
obtained lower bounds for $\Xi_{n,k}$ expressed with Delannoy numbers, which improve the previous ones asymptotically
for some ranges of the ratio $n/(n+k)$. In dimension $2$, El~Hilany \cite{EH} used tropical geometry to construct a
system of two equations in two variables with five monomials and seven positive solutions, so that $\Xi_{2,2}\ge7$.
Taking products of copies of this system gives $\Xi_{2m,2m}\ge7^m$. Nevertheless, all these lower bounds remain very far
from the upper bounds. For instance, for $n=k$ they grow like $7^{n/2}$, while for fixed $k$ they are of order
$(n/k)^k$, to be compared with the upper bound of order $2^{\binom k2}n^k$.

The main result of this paper is a construction which works for any number of variables and any number of monomials.
It gives the best known lower bound for $\Xi_{n,k}$ for all $n$ and $k$, except for $(n,k)=(2,2)$.

\begin{theorem}\label{thm:main}
For all $n\ge1$ and $k\ge0$,
\[
\Xi_{n,k}\ \ge\ \binom{n+k}{n}.
\]
More precisely, for every $N\ge n+1$ there is a configuration $\A=\{a_0,\dots,a_{N-1}\}\subset\R^n$ and a system
$f_1=\dots=f_n=0$ with support $\A$ for every equation, having at least $\binom{N-1}{n}$ nondegenerate positive
solutions.
\end{theorem}

Theorem~\ref{thm:main} recovers the exact values $\Xi_{1,k}=k+1$ and $\Xi_{n,1}=n+1$, and the improvement over the
previous lower bounds is often by a large factor. For instance, it gives $\Xi_{n,n}\ge\binom{2n}{n}$,
which grows like $4^n$, while the previous lower bounds grow like $7^{n/2}$. We give a detailed comparison in
Section~\ref{sec:comparison}.

The systems that we construct have a simple shape, and they have exactly $\binom{n+k}{n}$ positive solutions. For
$Q=(Q_1,\dots,Q_n)$ with $1<Q_1<\dots<Q_n$ and $M\ge n$, we consider the points
\[
a_k=\big(Q_1^{\,k},\dots,Q_n^{\,k}\big)\in\R^n,\qquad k=0,\dots,M,
\]
and the polynomial with a parameter $z$
\[
f(x;z)=\sum_{k=0}^{M}(-z)^k\,x^{a_k}.
\]

\begin{theorem}\label{thm:explicit}
For every $M\ge n\ge1$, there are integers $1<Q_1<\dots<Q_n$ and real numbers $y_1<\dots<y_n$ such that, for $t>0$
small enough, the system
\[
f(x;t^{-y_1})=f(x;t^{-y_2})=\dots=f(x;t^{-y_n})=0
\]
has exactly $\binom{M}{n}$ solutions in $\R^n_{>0}$, all of them nondegenerate. Moreover, all its solutions in
$(\mathbb{C}^*)^n$ are nondegenerate, and their number is $n!\,\mathrm{Vol}(\conv\{a_0,\dots,a_M\})$.
\end{theorem}

Theorem~\ref{thm:main} follows from Theorem~\ref{thm:explicit} with $M=n+k$. The system of Theorem~\ref{thm:explicit}
consists of one polynomial with a parameter, evaluated at the $n$ values $z_r=t^{-y_r}$ of the parameter, which satisfy
$0<z_1<\dots<z_n$. Its coefficient matrix is
\[
C=\big((-1)^k z_r^{\,k}\big)_{1\le r\le n,\ 0\le k\le M}=\big(z_r^{\,k}\big)\cdot\mathrm{diag}\big((-1)^k\big),
\]
and its exponent matrix, whose columns are the vectors $(1,a_k)$, is the Vandermonde matrix $\big(r_i^{\,k}\big)$ with
$r_0=1<r_1=Q_1<\dots<r_n=Q_n$. The Vandermonde matrices $\big(z_r^{\,k}\big)$ and $\big(r_i^{\,k}\big)$ are strictly totally
positive, that is, all their minors are positive (Section~\ref{subsec:systems}). The parameters $Q$ and $y$ can be chosen recursively, see Section~\ref{subsec:recursion}.

Our motivation comes from \cite{BDF}, where we construct, for all $n$ and $k$, a system of $n$ real polynomial equations
in $n$ variables with $n+k+1$ monomials having a root at $(1,\dots,1)$ of multiplicity at least $\binom{n+k}{n}$
\cite[Theorem~7.1]{BDF}. We asked there whether a small perturbation of the coefficients of this system gives
$\binom{n+k}{n}$ positive solutions \cite[Question~1.2]{BDF}, and we answered this question positively for $k=1$. Since
real solutions close to $(1,\dots,1)$ are positive, this amounts to showing that the $\binom{n+k}{n}$ solutions coming
out of $(1,\dots,1)$ can all be made real. We were not able to prove that such a perturbation exists in general, and
this was our motivation to construct directly systems with $\binom{n+k}{n}$ positive solutions. Our systems are not
perturbations of those of \cite{BDF}, so that \cite[Question~1.2]{BDF} remains open.

We use Viro's patchworking method for complete intersections \cite{St94}, in which positive solutions come from
alternating fully mixed cells of a mixed subdivision. We consider systems whose coefficients have alternating signs,
and we look for fully mixed cells which are sums of $n$ segments joining consecutive points. We first give necessary
and sufficient conditions on the heights for such a sum to be a cell (Proposition~\ref{prop:cellNS}). Our first attempt was to use affine heights. In dimension $2$,
this easily gives $\binom{N-1}{2}$ alternating fully mixed cells. In dimension $3$, one can still obtain $\binom{N-1}{3}$ cells with affine
heights, but this is more difficult, and we did not manage to treat the case $n\ge4$ in this way.

The idea which led us to the general case comes from the floor decompositions of tropical curves of Brugall\'e and
Mikhalkin \cite{BM07,BM}, see also the floor composition of tropical varieties of any dimension in \cite{BBL}. We construct the cells by induction on the dimension. If the last coordinates of the points
$a_0,\dots,a_M$ grow very fast with the index, then each point lies on its own floor. Removing the last coordinate of
the points $a_0,\dots,a_{l-1}$ gives a configuration with $l$ points in dimension $n-1$, and each cell of a system in
dimension $n-1$ with this support should give a cell in dimension $n$, by adding the segment $[a_{l-1},a_l]$ joining the
two highest floors. Since $\sum_{l=n}^{M}\binom{l-1}{n-1}=\binom{M}{n}$, this gives the expected number of cells, and
since the supports in dimension $n-1$ are nested, the number of monomials does not increase. Tropically, the cells
coming from dimension $n-1$ give elevators, which cross the floors of the last tropical hypersurface. In order to
realize this idea, we take heights depending linearly on the index of the points. With such heights, all the tropical
polynomials come from one tropical polynomial in one variable, and the cells are given by a linear interpolation
problem. Each step of the induction adds a new coordinate to the points, whose values grow much faster than the
previous ones, which explains the shape of the points $a_k$ in Theorem~\ref{thm:explicit}.

The paper is organized as follows. In Section~\ref{sec:background} we recall Viro's method in the form we need. In
Section~\ref{sec:consecutive} we consider Viro systems with alternating signs and we give necessary and sufficient
conditions on the heights for a sum of segments joining consecutive points to be a fully mixed cell. In
Section~\ref{sec:affine} we consider affine heights in dimensions $2$ and $3$. In Section~\ref{sec:general} we explain the idea of the
construction, we prove Theorems~\ref{thm:main} and~\ref{thm:explicit}, we describe the coefficient and exponent matrices
of our systems, and we show that our configurations have exactly $\binom{N-1}{n}$ fully mixed cells and that our
systems have exactly $\binom{N-1}{n}$ positive solutions. Finally, in Section~\ref{sec:comparison} we compare Theorem~\ref{thm:main} with the known lower
bounds.

\section{Background: Viro's method and fully mixed cells}\label{sec:background}

In this section we recall Viro's patchworking method for complete intersections \cite{St94}, in the form we need.
Positive solutions come from alternating fully mixed cells of a mixed subdivision, and these cells are described by
their dual points.

Let $\A=\{a_0,\dots,a_{N-1}\}\subset\R^n$ and choose, for each $r=1,\dots,n$, a \emph{height function}
$h_r\colon\A\to\R$, and a sign distribution $\varepsilon\colon\A\to\{\pm1\}$. For $t>0$ consider
\[
f_r(x)=\sum_{a\in\A}\varepsilon(a)\,t^{h_r(a)}\,x^{a},\qquad r=1,\dots,n .
\]
All equations have the same support $\A$, so the system involves $N$ monomials.

For $r=1,\dots,n$, we lift the $r$-th copy of $\A$ to $\widehat\A_r=\{(a,h_r(a))\}\subset\R^{n+1}$ and we put
$\widehat P_r=\conv\widehat\A_r$. The lower faces of $\widehat P_1+\dots+\widehat P_n$ project onto a subdivision of $n\conv(\A)$, the
\emph{mixed subdivision} induced by $(h_1,\dots,h_n)$. Each $n$-dimensional cell is a Minkowski sum
$F_1+\dots+F_n$, where $F_r$ is the projection of a lower face of $\widehat P_r$. For generic heights the subdivision is
fine, which means that $\dim(F_1+\dots+F_n)=\sum_r\dim F_r$ for every cell.

\begin{definition}
An $n$-dimensional cell is \emph{fully mixed} if every $F_r$ is a segment $[a,a']$ with $a,a'\in\A$. It is
\emph{alternating} if moreover $\varepsilon(a)\ne\varepsilon(a')$ for each of these $n$ segments.
\end{definition}

It is convenient to describe the cells by their dual points, as follows.

\begin{lemma}\label{lem:dual}
Fully mixed cells correspond bijectively to points $X\in\R^n$ such that, for every $r$, the minimum of
$\langle a,X\rangle+h_r(a)$ over $a\in\A$ is attained at exactly two points $a_r,a'_r$, and the $n$ vectors
$a'_r-a_r$ are linearly independent. The cell is $[a_1,a'_1]+\dots+[a_n,a'_n]$.
\end{lemma}

\begin{proof}
The lower face of $\widehat P_r$ with inner normal $(X,1)$ is the convex hull of the lifted points minimizing
$\langle a,X\rangle+h_r(a)$. The lower face of $\widehat P_1+\dots+\widehat P_n$ with inner normal $(X,1)$ is the sum of these faces. Thus it is
$n$-dimensional and it is a sum of $n$ segments if and only if the stated conditions are satisfied.
\end{proof}

The following result is a variation of the main theorem of \cite{St94} and of \cite[Theorem~3.4]{BSS}. We include its
proof, which follows the proof of \cite[Theorem~3.4]{BSS}, since we do not assume that the mixed subdivision is fine.

\begin{theorem}\label{thm:viro}
There exists $t_0>0$ such that for all $0<t<t_0$ the number of nondegenerate positive solutions of the system
$f_1=\dots=f_n=0$ is bounded from below by the number of alternating fully mixed cells. More precisely, for each
alternating fully mixed cell with dual point $X$, the system has a nondegenerate positive solution of the form
$t^Xz$, where $t^Xz=(t^{X_1}z_1,\dots,t^{X_n}z_n)$ and $z$ is close to $(1,\dots,1)$.
\end{theorem}

\begin{proof}
Let $\tau_1,\dots,\tau_m$ be the alternating fully mixed cells, and let $X^{(\ell)}$ be the dual point of $\tau_\ell$. For
$r=1,\dots,n$, let $[a_{r,\ell},a'_{r,\ell}]$ be the segment of $\tau_\ell$ corresponding to $f_r$, and let $\beta_{r,\ell}$ be
the minimum of $\langle a,X^{(\ell)}\rangle+h_r(a)$ over $a\in\A$, which is attained exactly at $a_{r,\ell}$ and $a'_{r,\ell}$
by Lemma~\ref{lem:dual}. We get
\begin{equation}\label{eq:viro-local}
\frac{f_r(t^{X^{(\ell)}}x)}{t^{\beta_{r,\ell}}}=f_r^{(\ell)}(x)+r^{(\ell)}_{r,t}(x),\qquad r=1,\dots,n,
\end{equation}
where $f_r^{(\ell)}(x)=\varepsilon(a_{r,\ell})x^{a_{r,\ell}}+\varepsilon(a'_{r,\ell})x^{a'_{r,\ell}}$ and $r^{(\ell)}_{r,t}(x)$ is a
polynomial each of whose coefficients is equal to a positive power of $t$ multiplied by a sign. Since $\tau_\ell$ is
alternating, we have $\varepsilon(a_{r,\ell})=-\varepsilon(a'_{r,\ell})$, so that the positive solutions of the binomial
system $f_1^{(\ell)}(x)=\dots=f_n^{(\ell)}(x)=0$ are the solutions of $\langle a'_{r,\ell}-a_{r,\ell},\log x\rangle=0$,
$r=1,\dots,n$. Since the vectors $a'_{r,\ell}-a_{r,\ell}$ are linearly independent, this system has one positive solution
$z_\ell=(1,\dots,1)$, which is nondegenerate. It follows that the system
$f_1^{(\ell)}(x)+r^{(\ell)}_{1,t}(x)=\dots=f_n^{(\ell)}(x)+r^{(\ell)}_{n,t}(x)=0$ has a nondegenerate solution close to
$z_\ell$ for $t>0$ small enough. More precisely, for all $\epsilon>0$, there exists $t_{\epsilon,\ell}>0$ such that for all
$0<t<t_{\epsilon,\ell}$, there exists a nondegenerate solution $z_{\ell,t}$ of this system such that
$\|z_{\ell,t}-z_\ell\|<\epsilon$. Then, using \eqref{eq:viro-local}, we get
$f_1(t^{X^{(\ell)}}z_{\ell,t})=\dots=f_n(t^{X^{(\ell)}}z_{\ell,t})=0$. Now choose $\epsilon$ small enough so that the balls of
radius $\epsilon$ centered at the points $z_\ell$ are contained in a compact set $K\subset\R^n_{>0}$. Since the points
$X^{(\ell)}$ are distinct, there exists $t_1>0$ such that for all $0<t<t_1$ the sets
$t^{X^{(\ell)}}K=\{t^{X^{(\ell)}}x\ :\ x\in K\}$, $\ell=1,\dots,m$, are pairwise disjoint. Set
$t_0=\min(t_1,t_{\epsilon,1},\dots,t_{\epsilon,m})$. Then, for $0<t<t_0$, each of these sets $t^{X^{(\ell)}}K$ contains a
nondegenerate positive solution $t^{X^{(\ell)}}z_{\ell,t}$ of the system $f_1=\dots=f_n=0$.
\end{proof}

Consequently, in order to construct systems with many positive solutions, it suffices to construct mixed subdivisions
with many alternating fully mixed cells. Note that Theorem~\ref{thm:viro} only uses the conditions of
Lemma~\ref{lem:dual} at the dual point of each cell. In particular, we need neither the heights to be generic nor the
mixed subdivision to be fine.

\section{Fully mixed cells with consecutive edges}\label{sec:consecutive}

In this section we consider Viro systems whose coefficients have alternating signs, and we look for fully mixed cells
which are sums of segments joining consecutive points. We give necessary and sufficient conditions on the heights for
such a cell to appear in the mixed subdivision. These cells are automatically alternating, so that each of them gives
a positive solution.

Let $\A=\{a_0,\dots,a_M\}\subset\R^n$ be a set of $N=M+1$ points, and let $h_{r,k}=h_r(a_k)$, $r=1,\dots,n$,
$k=0,\dots,M$, be the heights. We take $\varepsilon(a_k)=(-1)^k$, so that the Viro polynomials of
Section~\ref{sec:background} are
\[
f_r(x)=\sum_{k=0}^{M}(-1)^k\,t^{h_{r,k}}\,x^{a_k},\qquad r=1,\dots,n .
\]
For $j=1,\dots,M$, we consider the segment $E_j=[a_{j-1},a_j]$ and the vector $v_j=a_j-a_{j-1}$. The endpoints of $E_j$
have opposite signs. Let $K=\{j_1<\dots<j_n\}$ be an $n$-subset of $\{1,\dots,M\}$. We say that
\[
\tau_K=E_{j_1}+\dots+E_{j_n}
\]
is a fully mixed cell if it is a fully mixed cell of the mixed subdivision induced by $(h_1,\dots,h_n)$ in which the
segment $E_{j_r}$ corresponds to $f_r$, that is, $F_r=E_{j_r}$ in the notation of Section~\ref{sec:background}, for
$r=1,\dots,n$. Such a cell is alternating.

We use the following matrices. Let $E$ be the $n\times M$ matrix whose columns are $v_1,\dots,v_M$, and let $E_K$ be its
$n\times n$ submatrix formed by the columns $j_1,\dots,j_n$. Let $\Delta$ be the $n\times M$ matrix of the differences of
consecutive heights,
\[
\Delta=(\delta_{r,m})_{1\le r\le n,\ 1\le m\le M},\qquad \delta_{r,m}=h_{r,m-1}-h_{r,m},
\]
and let $\Delta_r$ be its $r$-th row. Writing $X\in\R^n$ as a row vector, we put
\[
S(X)=X\,E=\big(s_1(X),\dots,s_M(X)\big),\qquad s_m(X)=\langle v_m,X\rangle ,
\]
and $\eta_K=(\delta_{1,j_1},\dots,\delta_{n,j_n})\in\R^n$.

\begin{proposition}\label{prop:cellNS}
The cell $\tau_K$ is a fully mixed cell if and only if $\det E_K\ne0$ and the point $X_K=\eta_K\,E_K^{-1}$ satisfies the
following conditions for $r=1,\dots,n$. Let $d_r=S(X_K)-\Delta_r\in\R^M$, whose entry $d_r(j_r)$ vanishes. Then
\[
\sum_{m=k+1}^{j_r-1}d_r(m)<0\quad\text{for }0\le k\le j_r-2,
\qquad\text{and}\qquad
\sum_{m=j_r+1}^{k}d_r(m)>0\quad\text{for }j_r+1\le k\le M .
\]
In this case, $X_K$ is the dual point of $\tau_K$, the cell $\tau_K$ is alternating, and for $t>0$ small enough the
system $f_1=\dots=f_n=0$ has a nondegenerate positive solution of the form $t^{X_K}z$ with $z$ close to $(1,\dots,1)$.
\end{proposition}

\begin{proof}
By Lemma~\ref{lem:dual}, $\tau_K$ is a fully mixed cell if and only if the vectors $v_{j_1},\dots,v_{j_n}$ are linearly
independent and there exists $X\in\R^n$ such that, for $r=1,\dots,n$, the minimum of $\langle a_k,X\rangle+h_{r,k}$ over
$k=0,\dots,M$ is attained exactly at $k=j_r-1$ and $k=j_r$. The first condition reads $\det E_K\ne0$. The values at
$j_r-1$ and $j_r$ are equal if and only if $\langle v_{j_r},X\rangle=\delta_{r,j_r}$. These $n$ equalities read
$X\,E_K=\eta_K$, thus $X=X_K$. Note that $d_r(j_r)=s_{j_r}(X_K)-\delta_{r,j_r}=0$. Now, since
$a_k-a_{j_r}=-\sum_{m=k+1}^{j_r}v_m$ and $h_{r,k}-h_{r,j_r}=\sum_{m=k+1}^{j_r}\delta_{r,m}$ for $k<j_r$, we get
\[
\big(\langle a_k,X_K\rangle+h_{r,k}\big)-\big(\langle a_{j_r},X_K\rangle+h_{r,j_r}\big)=-\sum_{m=k+1}^{j_r}d_r(m)
=-\sum_{m=k+1}^{j_r-1}d_r(m)\qquad(k<j_r),
\]
and similarly
\[
\big(\langle a_k,X_K\rangle+h_{r,k}\big)-\big(\langle a_{j_r},X_K\rangle+h_{r,j_r}\big)=\sum_{m=j_r+1}^{k}d_r(m)
\qquad(k>j_r).
\]
The first difference vanishes for $k=j_r-1$. Therefore the minimum is attained exactly at $j_r-1$ and $j_r$ if and only
if the stated inequalities hold. Finally, the cell $\tau_K$ is alternating since the endpoints of each segment $E_j$
have opposite signs, and the last statement follows from Theorem~\ref{thm:viro}.
\end{proof}

Different sets $K$ give different cells. Consequently, the system $f_1=\dots=f_n=0$ has at least as many nondegenerate
positive solutions as the number of $n$-subsets $K$ of $\{1,\dots,M\}$ which satisfy the conditions of
Proposition~\ref{prop:cellNS}, and there are at most $\binom{M}{n}=\binom{N-1}{n}$ such subsets. Note that the
conditions of Proposition~\ref{prop:cellNS} are satisfied if $d_r(m)<0$ for $m<j_r$ and $d_r(m)>0$ for $m>j_r$, for
$r=1,\dots,n$.

We will use Proposition~\ref{prop:cellNS} for two kinds of heights.
\begin{itemize}
\item For affine heights $h_{r,k}=\langle c_r,a_k\rangle+e_r$ (Section~\ref{sec:affine}), we have
$\delta_{r,m}=-\langle c_r,v_m\rangle$, thus $d_r(m)=\langle v_m,X_K+c_r\rangle$. Then the conditions of
Proposition~\ref{prop:cellNS} mean that the minimum of $\langle a,X_K+c_r\rangle$ over $a\in\A$ is attained exactly at
$a_{j_r-1}$ and $a_{j_r}$, that is, $E_{j_r}$ is an edge of $\conv(\A)$ and $X_K+c_r$ is in the relative interior of
its inner normal cone.
\item For heights $h_{r,k}=-y_rk$ depending linearly on the index (Section~\ref{sec:general}), we have
$\delta_{r,m}=y_r$, thus $\Delta_r=(y_r,\dots,y_r)$, $\eta_K=y=(y_1,\dots,y_n)$ and $X_K=y\,E_K^{-1}$. Then
$d_r(m)=s_m(X_K)-s_{j_r}(X_K)$, and the conditions of Proposition~\ref{prop:cellNS} are satisfied if
$s_1(X_K)<\dots<s_M(X_K)$. This is the condition that we will use.
\end{itemize}

\section{A first approach: affine heights}\label{sec:affine}

In this section we consider affine heights, which was our first approach to Theorem~\ref{thm:main}. We count the
fully mixed cells in dimension $2$, where $\binom{N-1}{2}$ alternating fully mixed cells are easily obtained, and we
briefly explain what happens in higher dimension.

We consider affine heights $h_r(a)=\langle c_r,a\rangle+e_r$. Then each $\widehat P_r$ is a flat copy of $P=\conv(\A)$, so that each copy of $P$ is not
subdivided, while the mixed subdivision of $nP$ is. The polynomials can be written $f_r(x)=t^{e_r}g(t^{c_r}x)$ with
$g=\sum\varepsilon(a)x^a$. Thus the system is obtained from one polynomial and $n$ monomial rescalings of it. Note that
only the vertices of $P$ matter, since the polytopes $F_r$ are faces of $P$.

In this case, for $X$ dual to a cell, $X+c_r$ must lie in the relative interior of the inner normal cone $N_e$ of an
edge $e$ of $P$, as we already noted after Proposition~\ref{prop:cellNS}. In dimension $2$ these cones are rays, which makes the count explicit.

\begin{theorem}\label{thm:n2}
Let $n=2$, let $P$ have $V$ vertices and let $h_1,h_2$ be generic affine functions, $h_r(a)=\langle c_r,a\rangle+e_r$.
Let $k$ be the number of inner edge normals of $P$ lying strictly on one side of the line $\R(c_1-c_2)$. Then the
number of fully mixed cells is
\[
\binom{k}{2}+\binom{V-k}{2}\ \le\ \binom{V-1}{2}\ \le\ \binom{N-1}{2},
\]
and the bound $\binom{N-1}{2}$ is attained with all cells alternating.
\end{theorem}

\begin{proof}
Let $\nu_e$ be the inner normal of the edge $e$. A cell with $F_1=e$, $F_2=e'$ corresponds to
$X=-c_1+s\nu_e=-c_2+s'\nu_{e'}$ with $s,s'>0$, i.e.
\[
d:=c_1-c_2=s\nu_e-s'\nu_{e'}\in\operatorname{int}\operatorname{cone}(\nu_e,-\nu_{e'}).
\]
We measure angles from $d$. If $\nu_e$ has angle $\alpha\in(0,\pi)$, this condition holds if and only if $\nu_{e'}$ has
angle $\alpha'\in(\alpha,\pi)$, and symmetrically in the lower half-plane. Hence each unordered pair of edges whose
normals lie on the same side of $\R d$ gives exactly one cell, and no other pair gives a cell. Since the normals
positively span $\R^2$, we have $1\le k\le V-1$, and $\binom{k}{2}+\binom{V-k}{2}$ is maximal for $k\in\{1,V-1\}$.

It remains to show that the bound is attained. Take $a_i=(i,i^2)$, $i=0,\dots,N-1$, and $d$ horizontal. The $N-1$ edges of the lower chain of $P$ have
inner normals pointing upwards and the long edge has inner normal pointing downwards, so $k=N-1$. With
$\varepsilon(a_i)=(-1)^i$, the chain edges are the segments $E_j=[a_{j-1},a_j]$, $j=1,\dots,N-1$, of
Section~\ref{sec:consecutive}, so that the $\binom{N-1}{2}$ cells are the cells $E_i+E_j$, $1\le i<j\le N-1$, which are
alternating.
\end{proof}

\begin{figure}[ht]
\centering
\begin{minipage}{0.34\textwidth}\centering
\begin{tikzpicture}[scale=0.9]
\fill[gray!12] (1,3)--(0,1)--(0,0)--(1,0)--(3,1)--cycle;
\draw[thick] (1,3)--(0,1)--(0,0)--(1,0)--(3,1)--cycle;
\foreach \x/\y/\i/\s/\pos in {1/3/0/+/above,0/1/1/-/left,0/0/2/+/below left,1/0/3/-/below right,3/1/4/+/right}{
  \fill (\x,\y) circle (2.2pt);
  \node[\pos] at (\x,\y) {\small $a_{\i}^{\s}$};}
\node[above left] at (0.5,2) {\scriptsize $E_1$};
\node[left] at (0,0.5) {\scriptsize $E_2$};
\node[below] at (0.5,0) {\scriptsize $E_3$};
\node[below right] at (2,0.5) {\scriptsize $E_4$};
\node[above right] at (2,2) {\scriptsize $E_5$};
\draw[->,gray] (0.5,2)--++(0.31,-0.16);
\draw[->,gray] (0,0.5)--++(0.35,0);
\draw[->,gray] (0.5,0)--++(0,0.35);
\draw[->,gray] (2,0.5)--++(-0.16,0.31);
\draw[->,gray] (2,2)--++(-0.25,-0.25);
\end{tikzpicture}
\end{minipage}\hfill
\begin{minipage}{0.62\textwidth}\centering
\begin{tikzpicture}[scale=0.55]
\begin{scope}
\clip (-2.2,-4.6) rectangle (7.6,4.2);
\foreach \dx/\dy in {2/-1,1/0,0/1,-1/2,-1/-1}{
  \draw[blue,thick] (0,0)--++(8*\dx,8*\dy);
  \draw[red,thick,densely dashed] (3,-3)--++(8*\dx,8*\dy);}
\end{scope}
\fill[blue] (0,0) circle (3pt) node[left=6pt,fill=white,inner sep=1pt] {\small $-c_1$};
\fill[red] (3,-3) circle (3pt) node[left=6pt,fill=white,inner sep=1pt] {\small $-c_2$};
\foreach \x/\y/\lab/\pos in {6/-3/{E_1+E_2}/below,3/-1.5/{E_1+E_3}/above right,2/-1/{E_1+E_4}/below left,3/0/{E_2+E_3}/above right,1.5/0/{E_2+E_4}/above,0/3/{E_3+E_4}/left}{
  \fill (\x,\y) circle (3.5pt);
  \node[\pos,fill=white,inner sep=1pt,outer sep=3pt] at (\x,\y) {\scriptsize $\lab$};}
\node[blue] at (7.2,0.5) {\small $V_1$};
\node[red] at (7.2,-2.5) {\small $V_2$};
\end{tikzpicture}
\end{minipage}
\caption{Left: the Newton polygon $P$ of the points $a_0=(1,3)$, $a_1=(0,1)$, $a_2=(0,0)$, $a_3=(1,0)$ and
$a_4=(3,1)$, which are the images of the points $(i,i^2)$, $i=0,\dots,4$, under an affine map, with the signs
$\varepsilon(a_i)=(-1)^i$ and the inner normals of its edges $E_j=[a_{j-1},a_j]$, $j=1,\dots,4$, and $E_5=[a_4,a_0]$. Right: the tropical curves $V_1$ (blue)
and $V_2$ (red, dashed) for the affine heights $h_r(a)=\langle c_r,a\rangle$ with $c_1=(0,0)$ and $c_2=(-3,3)$. Each
$V_r$ is the translate by $-c_r$ of the codimension $1$ skeleton of the inner normal fan of $P$, whose rays are spanned
by $(2,-1)$, $(1,0)$, $(0,1)$, $(-1,2)$ and $(-1,-1)$. The normals of the four edges $E_1,\dots,E_4$ of the lower chain
lie on the same side of the line $\R(c_1-c_2)$, and the curves meet in $\binom{4}{2}=6$ points, dual to the alternating
fully mixed cells $E_i+E_j$, $1\le i<j\le4$.}
\label{fig:n2}
\end{figure}
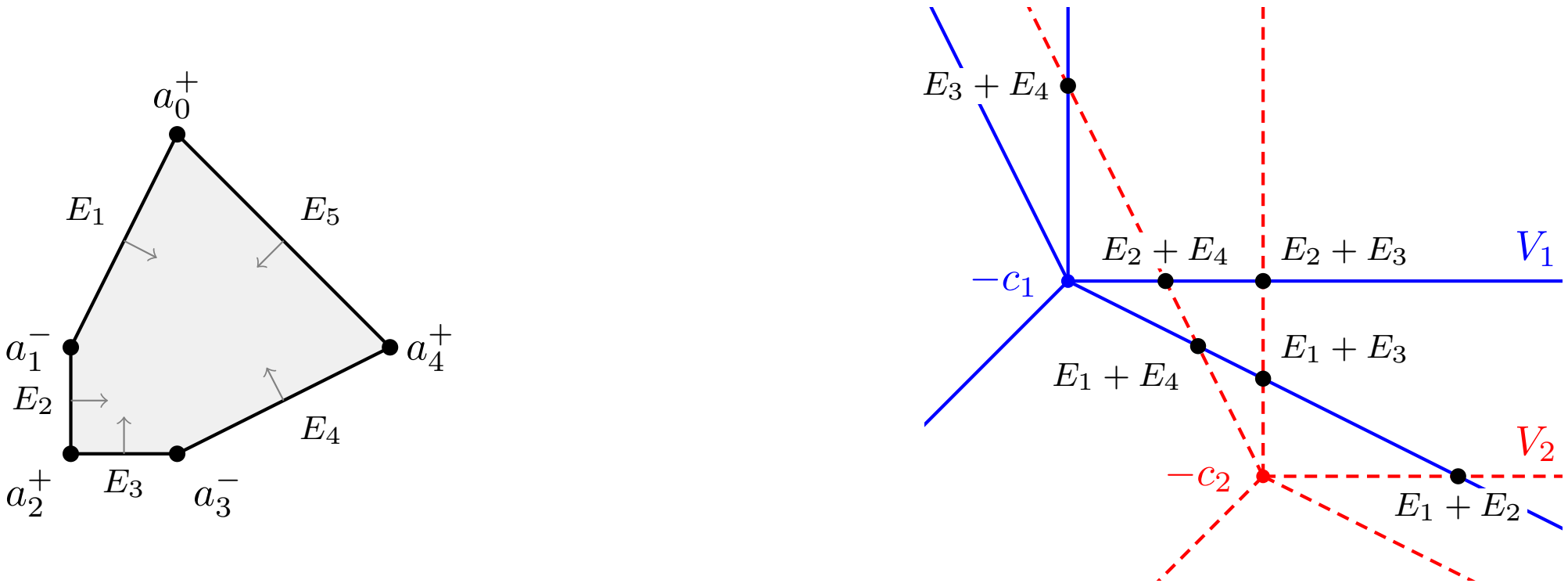

Thus, in dimension $2$, affine heights are enough. Moreover, the extremal configurations are completely understood.
Indeed, the edges of $P$ whose normals are on one side of $\R(c_1-c_2)$ form a chain, and every pair of edges of this
chain gives a cell. This is illustrated in Figure~\ref{fig:n2} for $N=5$.

For $n=3$, affine heights still give $\binom{N-1}{3}$ alternating fully mixed cells, but the construction is more
delicate. For instance, one can take the points $a_i=(2^i,4^i,8^i)$, $i=1,\dots,N$, and the system
\[
g(x_1,t^2x_2,x_3)=g(x_1,tx_2,x_3)=g(x_1,x_2,x_3)=0,\qquad g(x)=\sum_{i=1}^N(-1)^i\,x_1^{2^i}x_2^{4^i}x_3^{8^i},
\]
which corresponds to the heights $h_1(a)=2a_2$, $h_2(a)=a_2$ and $h_3=0$. We did not manage to obtain $\binom{N-1}{n}$
alternating fully mixed cells with affine heights for $n\ge4$. This is why we tried other heights in
Section~\ref{sec:general}, where we treat the general case.

\section{A construction in every dimension}\label{sec:general}

In this section we prove Theorem~\ref{thm:main} in every dimension. We first explain the idea of the construction. We
take heights $h_r(a_k)=-y_rk$ depending only on the index of the point. Then all the tropical polynomials come from one tropical polynomial in one variable, and,
by Proposition~\ref{prop:cellNS}, the cells $E_{j_1}+\dots+E_{j_n}$ are given by the solutions of a linear interpolation
problem whose interpolants are increasing. We solve this problem by induction on the dimension, adding at
each step a new coordinate to the points whose values grow much faster than the previous ones. We then describe
the coefficient and exponent matrices of the resulting systems. Finally, we show that our configurations have exactly
$\binom{N-1}{n}$ fully mixed cells, and we deduce that our systems have exactly $\binom{N-1}{n}$ positive solutions for
$t$ small enough.

\subsection{The idea of the construction}\label{subsec:idea}
In this subsection we explain the idea which led us to the heights $h_r(a_k)=-y_rk$. It is a recursive construction on
the dimension, which was inspired by the floor decompositions of tropical curves of Brugall\'e and Mikhalkin
\cite{BM07,BM}. In \cite{BBL}, a similar idea, called floor composition, is used to construct tropical varieties of
any dimension in $\R^{n}$ from tropical varieties in $\R^{n-1}$.

We want the cells in dimension $n$ to come from cells in dimension $n-1$. Assume that the last coordinates of the
points $a_0,\dots,a_M$ increase very fast with the index, so that each point $a_k$ lies on its own floor, that is, on
its own level of the last coordinate. For $l=1,\dots,M$, removing the last coordinate of the first $l$ points
$a_0,\dots,a_{l-1}$ gives a configuration $\A'_{l-1}$ of $l$ points in $\R^{n-1}$. Assume that, for each $l$, the system
formed by the first $n-1$ equations, restricted to the monomials of $\A'_{l-1}$, has $\binom{l-1}{n-1}$ alternating fully
mixed cells $E'_{j_1}+\dots+E'_{j_{n-1}}$ with $j_1<\dots<j_{n-1}\le l-1$, where $E'_j$ is the segment
$E_j$ without its last coordinate. We would like each of these cells to give the cell
\[
E_{j_1}+\dots+E_{j_{n-1}}+E_l
\]
in dimension $n$, where the segment $E_l$, which joins the two highest floors $a_{l-1}$ and $a_l$, corresponds to the
last equation. This would give
\[
\sum_{l=n}^{M}\binom{l-1}{n-1}=\binom{M}{n}=\binom{N-1}{n}
\]
cells. Moreover, since the configurations $\A'_0\subset\A'_1\subset\dots\subset\A'_M$ are nested, all these
lower-dimensional systems use the same monomials, so that the system in dimension $n$ still has $N$ monomials.

For this to work, the cells in dimension $n-1$ should not be destroyed when the new coordinate is added, and the last
equation should select, at each floor, the segment $E_l$ joining this floor to the previous one. Heights depending
linearly on the index make this possible. Indeed, by Proposition~\ref{prop:cellNS}, the cells are then given by the
solutions of a linear interpolation problem (Section~\ref{subsec:interp}), and adding a new coordinate amounts to adding
a new row $(Q^k)_k$ to the matrix $E$, with $Q$ large. At the top node $j_n$ this new row dominates, and its coefficient
is determined by the last equation, while at the lower nodes it is negligible, so that the cells of dimension $n-1$ are
preserved. This is the recursion of Section~\ref{subsec:recursion}, where $Q$ large plays the role of the degeneration
which produces the floors.

\begin{figure}[htbp]
\centering
\begin{tikzpicture}[scale=1.1]
\definecolor{elev}{rgb}{0,0,0.8}
\definecolor{sheet}{rgb}{0.85,0,0}
\fill[gray!10] (0.3,0.65) rectangle (4.7,1.35);
\fill[gray!10] (0.3,1.65) rectangle (4.7,2.35);
\fill[gray!10] (0.3,2.65) rectangle (4.7,3.35);
\fill[gray!10] (0.3,3.65) rectangle (4.7,4.35);
\draw[color=sheet,thick,dashed] (0.3,1)--(4.7,1); \node[right] at (4.7,1) {\small $S_1$};
\draw[color=sheet,thick,dashed] (0.3,2)--(4.7,2); \node[right] at (4.7,2) {\small $S_2$};
\draw[color=sheet,thick,dashed] (0.3,3)--(4.7,3); \node[right] at (4.7,3) {\small $S_3$};
\draw[color=sheet,thick,dashed] (0.3,4)--(4.7,4); \node[right] at (4.7,4) {\small $S_4$};
\draw[color=elev,thick] (1,1)--(1,4.6); \node[above] at (1,4.6) {\small $\{1\}$};
\draw[color=elev,thick] (2,2)--(2,4.6); \node[above] at (2,4.6) {\small $\{2\}$};
\draw[color=elev,thick] (3,3)--(3,4.6); \node[above] at (3,4.6) {\small $\{3\}$};
\draw[color=elev,thick] (4,4)--(4,4.6); \node[above] at (4,4.6) {\small $\{4\}$};
\foreach \p in {(1,2),(1,3),(1,4),(2,3),(2,4),(3,4)}{\fill \p circle (2.2pt);}
\draw[->] (0,0)--(0,5.1) node[left] {\small $-\log_{Q_2}X_2$};
\draw[->] (0,0)--(5.3,0) node[below] {\small $-\log_{Q_1}(X_1/\delta)$};
\end{tikzpicture}
\caption{A schematic picture of the construction for $n=2$ and $N=5$, in the coordinates $-\log_{Q_1}(X_1/\delta)$ and
$-\log_{Q_2}X_2$. The elevators of $V_1$ (blue), dual to the segments $E_1,\dots,E_4$, are close to vertical lines,
and the sheets of $V_2$ (red, dashed) are close to horizontal lines in the slabs $S_1,\dots,S_4$. The six dual points
of the cells $E_{j_1}+E_{j_2}$ are close to the points $(j_1,j_2)$, $1\le j_1<j_2\le4$.}
\label{fig:floors}
\end{figure}
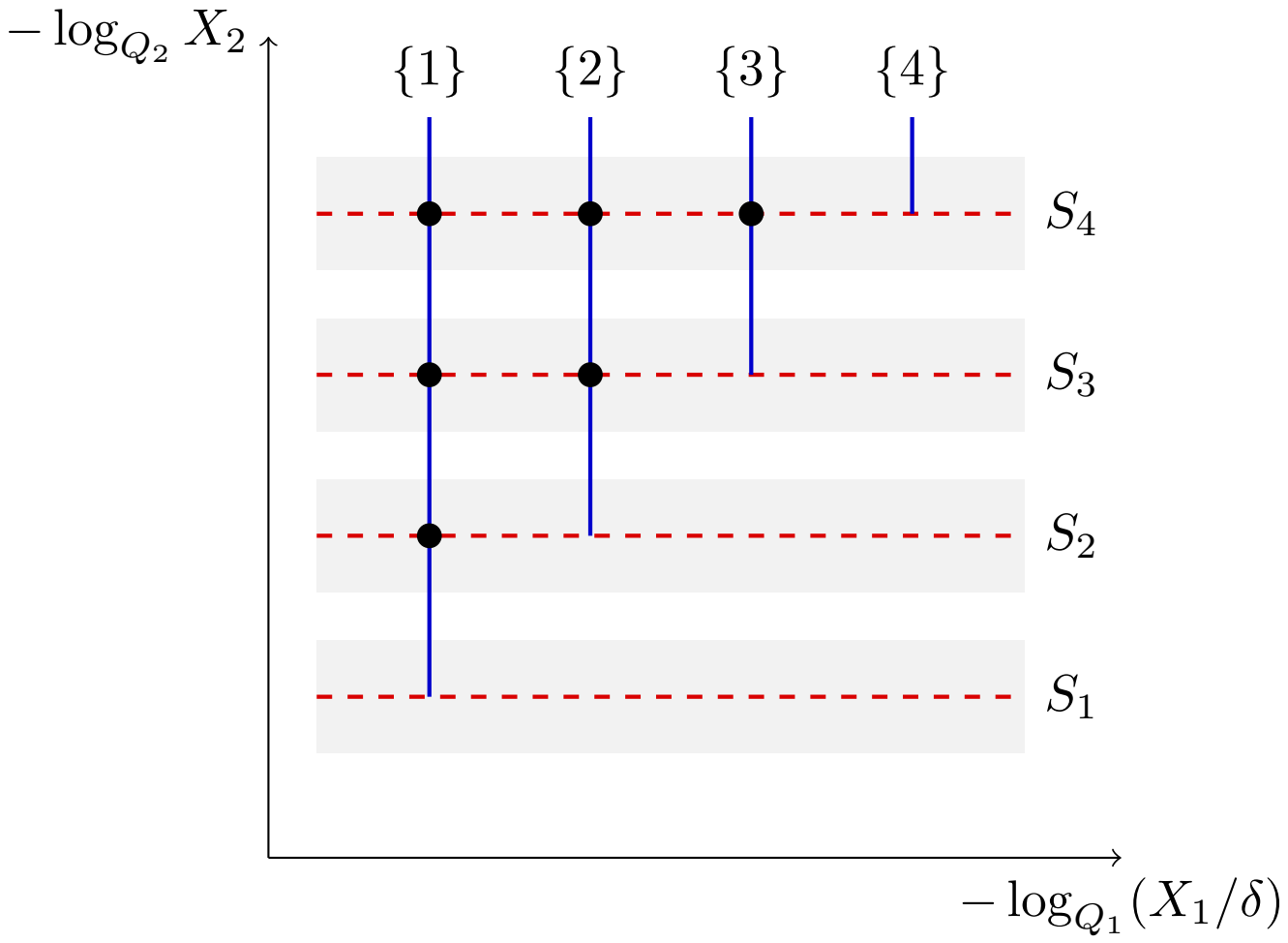

Figure~\ref{fig:floors} gives a schematic picture of the construction for $n=2$ and $N=5$, obtained from the
recursion of Section~\ref{subsec:recursion} with $Q_1\ll Q_2$ and $y=(\delta,1)$. In suitable logarithmic coordinates,
the tropical curve $V_1$ consists, near the dual points, of almost vertical half-lines, the elevators, one for each
segment $E_{j_1}$, and the tropical curve $V_2$ consists of almost horizontal pieces, one for each floor
$j=1,\dots,M$. Each elevator crosses the floors above it, and the $\binom{4}{2}=6$ intersection points are the dual
points of the cells $E_{j_1}+E_{j_2}$, $1\le j_1<j_2\le4$.

\subsection{Heights depending linearly on the index}\label{subsec:interp}
In this subsection we apply Proposition~\ref{prop:cellNS} to heights depending linearly on the index of the points,
and we reduce the construction of the cells to a problem of linear interpolation.

We keep the notation of Section~\ref{sec:consecutive}, and we take
\[
h_r(a_k)=-y_r\,k,\qquad y_1<y_2<\dots<y_n,\qquad \varepsilon(a_k)=(-1)^k ,
\]
so that the Viro polynomials are
\[
f_r(x)=\sum_{k=0}^{M}(-1)^k\,t^{-y_rk}\,x^{a_k},\qquad r=1,\dots,n .
\]
Recall that $E$ is the $n\times M$ matrix whose columns are the vectors
$v_k=a_k-a_{k-1}$. It determines the points $a_k=a_0+v_1+\dots+v_k$ up to translation, and a translation
$a_k\mapsto a_k+\theta$, with $\theta\in\R^n$, multiplies every $f_r$ by the monomial $x^\theta$, which does not change
the solutions in $(\mathbb{C}^*)^n$.

For a row vector $\sigma\in\R^M$ we write $\sigma=(\sigma(1),\dots,\sigma(M))$, and we put $y=(y_1,\dots,y_n)$.

\begin{definition}\label{def:good}
Let $E$ be an $n\times M$ matrix and $y=(y_1,\dots,y_n)\in\R^n$ with $y_1<\dots<y_n$. The pair $(E,y)$ is \emph{good} if for every $n$-subset
$K=\{j_1<\dots<j_n\}$ of $\{1,\dots,M\}$:
\begin{enumerate}
\item $\det E_K\ne0$, and
\item the row vector $\sigma_K=y\,E_K^{-1}E\in\R^M$ is strictly increasing: $\sigma_K(1)<\sigma_K(2)<\dots<\sigma_K(M)$.
\end{enumerate}
\end{definition}

Note that, by condition~1, $X_K=y\,E_K^{-1}$ is the unique $X\in\R^n$ such that $s_{j_r}(X)=y_r$ for $r=1,\dots,n$, and
that $\sigma_K=S(X_K)$.

\begin{proposition}\label{prop:reduction}
Let $(E,y)$ be good, where $E$ is the matrix whose columns are the vectors $v_k=a_k-a_{k-1}$. Then for every $n$-subset $K=\{j_1<\dots<j_n\}$, the cell
$\tau_K=E_{j_1}+\dots+E_{j_n}$ is an alternating fully mixed cell with dual point $X_K=y\,E_K^{-1}$. In particular
there are at least $\binom{N-1}{n}$ alternating fully mixed cells, and the system $f_1=\dots=f_n=0$ has at least
$\binom{N-1}{n}$ nondegenerate positive solutions for $t>0$ small enough.
\end{proposition}

\begin{proof}
With the notation of Section~\ref{sec:consecutive}, we have $\delta_{r,m}=y_r$ for all $r$ and $m$, so that
$\eta_K=y$ and the point $X_K$ of Proposition~\ref{prop:cellNS} is $y\,E_K^{-1}$. Moreover, $S(X_K)=\sigma_K$ and
$\sigma_K(j_r)=y_r$, thus $d_r(m)=\sigma_K(m)-\sigma_K(j_r)$. Since $(E,y)$ is good, we have $\det E_K\ne0$, and
$\sigma_K$ is strictly increasing, so that $d_r(m)<0$ for $m<j_r$ and $d_r(m)>0$ for $m>j_r$. Therefore the conditions
of Proposition~\ref{prop:cellNS} are satisfied, and $\tau_K$ is an alternating fully mixed cell with dual point
$X_K$. Since different sets $K$ give different cells and there are $\binom{M}{n}=\binom{N-1}{n}$ sets $K$, the last
statement follows from Theorem~\ref{thm:viro}.
\end{proof}

Let us explain why heights depending linearly on the index are convenient. For $X\in\R^n$, put $Y_k=\langle a_k,X\rangle$
and consider the tropical polynomial in one variable $\varphi_X(w)=\min_{0\le k\le M}(Y_k-kw)$. The tropicalization of
$f_r$ is
\[
F_r(X)=\min_{0\le k\le M}\big(\langle a_k,X\rangle-y_rk\big)=\varphi_X(y_r),
\]
so that all the tropical polynomials $F_1,\dots,F_n$ come from the single tropical polynomial $\varphi_X$. The graphs of
the monomials $k-1$ and $k$ of $\varphi_X$ are lines which meet at $w=s_k(X)$. When $s_1(X)<\dots<s_M(X)$, the tropical
roots of $\varphi_X$ are exactly $s_1(X),\dots,s_M(X)$, and at $s_k(X)$ the minimum is attained exactly at the
monomials $k-1$ and $k$. Thus, in Proposition~\ref{prop:reduction}, the point $X_K$ is dual to $\tau_K$ because $y_r$
is the root $s_{j_r}(X_K)$ of $\varphi_{X_K}$ for $r=1,\dots,n$. Note also that, by Proposition~\ref{prop:cellNS},
condition~2 of Definition~\ref{def:good} could be replaced by weaker conditions on the partial sums of the entries of
$\sigma_K-\sigma_K(j_r)$, but the condition that $\sigma_K$ is increasing is more convenient for the recursion.

Note that if we replace $E$ by $GE$ with $G\in GL_n(\R)$, then $(GE)_K=GE_K$ and $y\,(GE_K)^{-1}GE=y\,E_K^{-1}E$, so that the
vectors $\sigma_K$ do not change. Hence the property of being good only depends on the row span $\Sigma$ of $E$, which
is a subspace of dimension $n$ of $\R^M$, and we also say that $(\Sigma,y)$ is good. The vector $\sigma_K$ is the unique
vector of $\Sigma$ whose entries at the positions $j_1,\dots,j_n$ are $y_1,\dots,y_n$, and we call it the
\emph{interpolant} of $y$ on $K$.

By Proposition~\ref{prop:reduction}, in order to prove Theorem~\ref{thm:main}, it suffices to find a good pair
$(\Sigma,y)$ for every $M\ge n$. Condition~2 of Definition~\ref{def:good} asks that all the $\binom{M}{n}$ interpolants
are increasing. This is not automatic, since an interpolant of increasing data may oscillate, as shown in the following
remark.

\begin{remark}\label{rem:polyinterp}
Polynomial interpolation does not give good pairs in general, since an interpolant of increasing data by a polynomial
of degree $n-1$ may decrease. For instance, take $M=6$, let $\Sigma$ be the row span of the matrix with rows $(1,\dots,1)$, $(1,2,\dots,M)$ and $(1,4,\dots,M^2)$, and
take $y=(-1,0,1)$ and $K=\{1,2,6\}$. The interpolant is $\sigma(k)=-\frac{23}{10}+\frac{29}{20}k-\frac{3}{20}k^2$, that is,
$(\sigma(1),\dots,\sigma(6))=(-1,0,0.7,1.1,1.2,1)$, which decreases at the end.
\end{remark}

Up to translation, choosing the support $\A$ amounts to choosing the matrix $E$, and only its row span matters. In
order to avoid oscillations as in
Remark~\ref{rem:polyinterp}, we will take a matrix $E$ whose rows are exponentials with very different growth rates. For $Q>0$, let
\[
e_Q=(Q,Q^2,\dots,Q^M)\in\R^M ,
\]
so that $e_1=(1,\dots,1)$. For $1<Q_1<\dots<Q_n$, the matrix with rows $e_{Q_1},\dots,e_{Q_n}$ has columns $(Q_1^{\,k},\dots,Q_n^{\,k})$,
$k=1,\dots,M$. This matrix satisfies condition~1 of Definition~\ref{def:good}. Indeed, denoting it by $E$, if
$\det E_K=0$ for some $K=\{j_1<\dots<j_n\}$, there is a nonzero $c\in\R^n$ with $\sum_ic_iQ_i^{\,j_r}=0$ for
$r=1,\dots,n$. Then the function $\tau\mapsto\sum_ic_ie^{\tau\log Q_i}$ has $n$ real zeros, which is impossible since,
by Descartes' rule of signs, a nonzero combination of $n$ exponentials with distinct rates has at most $n-1$ real
zeros. In fact all the minors of this matrix are positive (Proposition~\ref{prop:exponentTP}). It remains to choose
$Q_1,\dots,Q_n$ and $y$ so that condition~2 is also satisfied, which is done in the next subsection.

\subsection{The recursion}\label{subsec:recursion}
In this subsection we solve the interpolation problem by induction on the dimension, and we prove
Theorem~\ref{thm:main}. The row spans we use are spanned by exponential rows $e_Q$, $Q>1$. The idea is the following.
Let $\Sigma'\subset\R^M$ be a subspace of dimension $n-1$, let $Q>1$ and let $K=\{j_1<\dots<j_n\}$. We write a vector of
$\mathrm{span}(e_Q)\oplus\Sigma'$ as $\sigma=ae_Q+\sigma'$ with $a\in\R$ and $\sigma'\in\Sigma'$. For $r<n$, the entry of
$ae_Q$ at $j_r$ is equal to its entry $aQ^{j_n}$ at $j_n$ multiplied by $Q^{j_r-j_n}\le1/Q$. Therefore, when $Q$ is large,
the interpolation conditions at $j_1,\dots,j_{n-1}$ only involve $\sigma'$, up to a small error, while the condition at
$j_n$ determines $aQ^{j_n}$.

In dimension $1$, we take $\Sigma_1=\mathrm{span}(e_{Q_1})$ with $Q_1>1$ and $y=(1)$. The interpolant through $(j,1)$ is
$Q_1^{k-j}$, which is increasing. We recover in this way that a polynomial in one variable with $N$ monomials can have
$N-1$ positive roots, which is the bound given by Descartes' rule of signs.

To go from dimension $n-1$ to dimension $n$, we add one exponential row, much faster than all the previous ones, and
we rescale the old targets:
\[
\Sigma_n=\mathrm{span}\big(e_{Q_n}\big)\oplus\Sigma_{n-1},\qquad y^{(n)}=\big(\delta_n\,y^{(n-1)},\ 1\big),\qquad
Q_1\ll Q_2\ll\dots\ll Q_n .
\]
For $K=\{j_1<\dots<j_n\}$, we write the interpolant as $\sigma=ae_{Q_n}+\sigma'$ with $\sigma'\in\Sigma_{n-1}$. By the
observation above, $\sigma'$ is close to the interpolant of the targets $\delta_ny^{(n-1)}$ on $j_1,\dots,j_{n-1}$, which is
increasing by induction. At the top node we have
$aQ_n^{\,j_n}\approx1-\sigma'(j_n)$, and since $\delta_n$ is small, $\sigma'$ is small and $a>0$. Thus $\sigma$ is
approximately the sum of two increasing row vectors. Unrolling the recursion, we get
\[
\Sigma_n=\mathrm{span}\big(e_{Q_1},\dots,e_{Q_n}\big),\qquad
y^{(n)}=\big(\delta_n\cdots\delta_2,\ \delta_n\cdots\delta_3,\ \dots,\ \delta_n,\ 1\big).
\]

We now make this argument rigorous.

\begin{lemma}\label{lem:onesided}
Let $n\ge2$ and let $(\Sigma',y')$ be good, with $\dim\Sigma'=n-1$. For $Q>1$ and $\delta>0$ put
$\Sigma_Q=\mathrm{span}(e_Q)\oplus\Sigma'$ and $y=(\delta y',1)$. There is $\delta_0>0$ such that for each $0<\delta<\delta_0$
there is $Q_0$ with $(\Sigma_Q,y)$ good for all $Q>Q_0$.
\end{lemma}

\begin{proof}
We first define $\delta_0$. For an $(n-1)$-subset $K'$ of $\{1,\dots,M\}$, let $\sigma'_{K'}$ be the interpolant of $y'$
on $K'$, which is strictly increasing since $(\Sigma',y')$ is good. We put
\[
R=\max_{K',k}\big|\sigma'_{K'}(k)\big|,\qquad
\gamma=\min_{K',k}\big(\sigma'_{K'}(k+1)-\sigma'_{K'}(k)\big),
\]
where $K'$ runs over the $(n-1)$-subsets of $\{1,\dots,M\}$, and $1\le k\le M$ (and $k\le M-1$ for $\gamma$). Since there
are finitely many interpolants $\sigma'_{K'}$, we have $\gamma>0$, and $R>0$. We put $\delta_0=1/(2R)$ and we fix
$0<\delta<\delta_0$. Note that $y=(\delta y',1)$ is increasing, since $\delta y'_{n-1}\le\delta R<1$.

We now fix an $n$-subset $K=\{j_1<\dots<j_n\}$, and we put $K'=\{j_1,\dots,j_{n-1}\}$ and $j=j_n$. A vector of
$\Sigma_Q$ can be written $\sigma=ae_Q+\sigma'$ with $a\in\R$ and $\sigma'\in\Sigma'$. Putting $c=aQ^{j}$, we get
\[
\sigma(k)=c\,Q^{k-j}+\sigma'(k),\qquad k=1,\dots,M .
\]
The interpolation conditions $\sigma(j_r)=\delta y'_r$ for $r<n$ and $\sigma(j)=1$ read
\[
c\,Q^{j_r-j}+\sigma'(j_r)=\delta y'_r\quad(r<n),\qquad c+\sigma'(j)=1 .
\]
This is a linear system of $n$ equations in the $n$ unknowns $(c,\sigma')\in\R\times\Sigma'$, whose coefficients
depend continuously on $\varepsilon=1/Q$, since $Q^{j_r-j}=\varepsilon^{\,j-j_r}$ with $j-j_r>0$. For $\varepsilon=0$,
it becomes
\[
\sigma'(j_r)=\delta y'_r\quad(r<n),\qquad c=1-\sigma'(j).
\]
Since $(\Sigma',y')$ is good, the evaluation map $\Sigma'\to\R^{K'}$ is bijective. Hence this limit system has the
unique solution $\sigma'=\delta\sigma'_{K'}$ and $c=c_0:=1-\delta\sigma'_{K'}(j)$. Therefore the determinant of the
system does not vanish at $\varepsilon=0$, so that it does not vanish for $\varepsilon$ small enough. This means that
for $Q$ large enough the evaluation map $\Sigma_Q\to\R^K$ is bijective, which is condition~1 of
Definition~\ref{def:good}. Moreover, the solution $(c,\sigma')$ depends continuously on $\varepsilon$, so that
$c\to c_0$ and $\sigma'(k)\to\delta\sigma'_{K'}(k)$ for all $k$ when $Q\to\infty$.

It remains to show that the interpolant $\sigma$ is strictly increasing for $Q$ large. For $1\le k\le M-1$, we have
\[
\sigma(k+1)-\sigma(k)=c\,Q^{k-j}(Q-1)+\big(\sigma'(k+1)-\sigma'(k)\big).
\]
Since $\delta R<\frac12$, we have $c_0\ge\frac12$, so that $c>0$ for $Q$ large, and the first term is positive. The
second term tends to $\delta\big(\sigma'_{K'}(k+1)-\sigma'_{K'}(k)\big)\ge\delta\gamma>0$. Consequently,
$\sigma(k+1)-\sigma(k)>0$ for $Q$ large enough, which is condition~2 of Definition~\ref{def:good}. Since there are
finitely many sets $K$, there is $Q_0$ such that both conditions hold for all $K$ and all $Q>Q_0$.
\end{proof}

Let us comment on the order in which the parameters are chosen in Lemma~\ref{lem:onesided}. First, $\delta$ is
chosen small enough. Then the old targets $\delta y'_1,\dots,\delta y'_{n-1}$ are small compared with the new target
$1$, and this implies that $c>0$, that is, the coefficient $a$ of the new exponential row is positive. Second, $Q$ is chosen large
enough, depending on $\delta$. Then the part $\sigma'$ of the interpolant is close to $\delta\sigma'_{K'}$. Since the
differences between consecutive entries of $\delta\sigma'_{K'}$ are at least $\delta\gamma$, the differences between
consecutive entries of $\sigma'$ remain positive.

\begin{proof}[Proof of Theorem~\ref{thm:main}]
For $n=1$, we use $\Sigma_1$. For $n\ge2$, we apply Lemma~\ref{lem:onesided} $n-1$ times, choosing at each step first
$\delta_j$ and then $Q_j$. Since any $Q>Q_0$ works in Lemma~\ref{lem:onesided}, we can choose integers
$Q_1,\dots,Q_n$. We obtain a good pair $(\Sigma_n,y^{(n)})$. We now take the points
\[
a_k=(Q_1^{\,k},\dots,Q_n^{\,k}),\qquad k=0,\dots,M,
\]
which have integer coordinates. The $i$-th coordinate of $v_k=a_k-a_{k-1}$ is $(Q_i-1)Q_i^{\,k-1}=\frac{Q_i-1}{Q_i}\,Q_i^{\,k}$,
so that $E=G\,E'$, where $E'$ is the matrix with rows $e_{Q_1},\dots,e_{Q_n}$ and
$G=\mathrm{diag}\big(\frac{Q_1-1}{Q_1},\dots,\frac{Q_n-1}{Q_n}\big)$. Hence the row span of $E$ is $\Sigma_n$, the pair
$(E,y^{(n)})$ is good, and Proposition~\ref{prop:reduction} gives a system with at least $\binom{N-1}{n}$ nondegenerate
positive solutions for $t>0$ small enough. It remains to note that
$\binom{N-1}{n}=\binom{n+k}{n}$ when $N=n+k+1$.
\end{proof}

For $n=2$, the recursion can be made completely explicit, as shown by the following example.

\begin{example}\label{ex:dim2}
Let $M\ge2$ and $1<Q_1<Q_2$ with $Q_2>Q_1^{M-1}$. We show that for every $\delta$ such that
$Q_2^{-1}<\delta<Q_1^{-(M-1)}$, the pair formed by $\Sigma_2=\mathrm{span}(e_{Q_2},e_{Q_1})$ and $y=(\delta,1)$ is good.
Let $j_1<j_2$, put $\alpha=j_2-j_1$, and write $\sigma=ae_{Q_2}+be_{Q_1}$, that is, $\sigma(k)=aQ_2^k+bQ_1^k$. The linear
system $\sigma(j_1)=\delta$, $\sigma(j_2)=1$ has determinant $D=Q_2^{j_1}Q_1^{j_1}\big(Q_1^{\alpha}-Q_2^{\alpha}\big)<0$,
and Cramer's rule gives
\[
a=\frac{Q_1^{j_1}\big(\delta Q_1^{\alpha}-1\big)}{D},\qquad b=\frac{Q_2^{j_1}\big(1-\delta Q_2^{\alpha}\big)}{D}.
\]
Since $1\le\alpha\le M-1$, we have $\delta Q_1^{\alpha}<1$ and $\delta Q_2^{\alpha}>1$, so that $a>0$ and $b>0$. Therefore
$\sigma$ is the sum of two increasing row vectors, hence it is increasing.

The condition $Q_2>Q_1^{M-1}$ means that the new scale dominates the whole range of the old one.
\end{example}

\subsection{The resulting systems: coefficient and exponent matrices}\label{subsec:systems}
In this subsection we describe the coefficient matrix and the exponent matrix of the systems of
Theorem~\ref{thm:explicit}, and we show that they are Vandermonde matrices, up to the signs of the columns of the
coefficient matrix. Recall that a system with common support $\{a_0,\dots,a_M\}\subset\R^n$ can be written
$C\,x^{a}=0$, where $C$ is its $n\times N$ coefficient matrix, and that its exponent matrix is the $(n+1)\times N$ matrix
whose columns are the vectors $(1,a_k)$, ordered by $k$. Throughout this subsection, $a_k=(Q_1^{\,k},\dots,Q_n^{\,k})$
are the points of Theorem~\ref{thm:explicit}, which we used in the proof of Theorem~\ref{thm:main}.

We first describe the coefficient matrix. With $z_r=t^{-y_r}$, the polynomials of Theorem~\ref{thm:explicit} are
\[
f(x;z_r)=\sum_{k=0}^{M}(-1)^k\,t^{-y_rk}\,x^{a_k}=\sum_{k=0}^{M}(-z_r)^k\,x^{a_k},\qquad
C=\big(z_r^{\,k}\big)_{r,k}\cdot\operatorname{diag}\big((-1)^k\big).
\]
Thus the system is obtained from one polynomial with a parameter $z$, evaluated at the values $0<z_1<\dots<z_n$ of this
parameter. Note that these values are increasing since $y_1<\dots<y_n$ and $t<1$. By the proof of
Proposition~\ref{prop:exponentTP} below, the Vandermonde matrix $(z_r^{\,k})$ is strictly totally positive, so that $C$
is totally positive up to the alternating signs of its columns.

Finally, the exponent matrix is the Vandermonde matrix
\[
W=\begin{pmatrix}1&1&1&\cdots\\ 1&Q_1&Q_1^2&\cdots\\ \vdots&&&\\ 1&Q_n&Q_n^2&\cdots\end{pmatrix}=\big(r_i^{\,k}\big),\qquad
r_0=1<r_1=Q_1<\dots<r_n=Q_n ,
\]
and $a_k$ is the point $\Gamma(k)$ of the exponential moment curve $\Gamma(\tau)=(e^{\lambda_1\tau},\dots,e^{\lambda_n\tau})$,
where $\lambda_i=\log Q_i$. Recall that real functions $u_0,\dots,u_m$ on an interval $I$ form a \emph{Chebyshev system}
if every nonzero linear combination of them has at most $m$ zeros in $I$. For instance, by Descartes' rule of signs,
exponentials $e^{\lambda_0\tau},\dots,e^{\lambda_m\tau}$ with distinct rates $\lambda_0,\dots,\lambda_m$ form a Chebyshev
system on $\R$.

\begin{proposition}\label{prop:exponentTP}
The matrix $W$ is strictly totally positive, that is, all its minors are positive. The same holds for the matrix with
rows $e_{Q_1},\dots,e_{Q_n}$, which is a submatrix of $W$, and for the matrix $E$ whose columns are the vectors
$a_k-a_{k-1}$, which is obtained from it by multiplying its rows by positive numbers. Consequently, the row span of
$W$ lies in $\mathrm{Gr}^{>0}(n+1,N)$, every affine hyperplane meets $\Gamma$ in at most $n$ points, and
for $n\ge2$ the polytope $\conv\{a_0,\dots,a_M\}$ is combinatorially equivalent to the cyclic polytope $C(N,n)$, with
all the points $a_k$ as vertices.
\end{proposition}

\begin{proof}
We first show that for $0<r_0<\dots<r_m$ and real numbers $k_0<\dots<k_m$, the generalized Vandermonde determinant
$\Delta=\det(r_i^{\,k_j})_{0\le i,j\le m}$ is positive. If $\Delta=0$, there is a nonzero $c\in\R^{m+1}$ such that the
function $\tau\mapsto\sum_ic_ir_i^{\,\tau}=\sum_ic_ie^{\tau\log r_i}$ vanishes at $k_0,\dots,k_m$, which is impossible
since, by Descartes' rule of signs, a nonzero combination of $m+1$ exponentials with distinct rates has at most $m$ real
zeros. Thus $\Delta$ does not vanish on the connected set $\{0<r_0<\dots<r_m\}$, so that it has a constant sign there.
Taking $r_i=R^{\,i}$ with $R$ large, the term $\prod_ir_i^{\,k_i}=R^{\sum_iik_i}$ of $\Delta$ dominates all the other
terms of the expansion of $\Delta$, by the rearrangement inequality, so that $\Delta>0$. Since every square submatrix of
$W$ has this form, the matrix $W$ is strictly totally positive. This also means that the functions $1,e^{\lambda_1\tau},\dots,e^{\lambda_n\tau}$ form a
Chebyshev system, and thus every affine hyperplane meets $\Gamma$ in at most $n$ points. Therefore the oriented matroid of
$\{a_0,\dots,a_M\}$ is alternating, and it follows from Gale's evenness criterion that $\conv\{a_0,\dots,a_M\}$ is combinatorially equivalent
to a cyclic polytope.
\end{proof}

To summarize, up to the alternating signs of the columns of $C$, \emph{both} matrices are Vandermonde matrices. The exponent matrix has rows $(r_i^{\,k})$ with $1<Q_1<\dots<Q_n$, and the
coefficient matrix has rows $(z_r^{\,k})$ with $z_r=t^{-y_r}$. Both are strictly totally positive. We find the same
structure in the example with affine heights at the end of Section~\ref{sec:affine}. It is also the
setting of Proposition~\ref{prop:exact} below, which gives the matching upper bound for the number of cells. Note
finally that the exponents are huge, but degrees play no role in fewnomial bounds.

\subsection{Exact number of cells and of positive solutions}
In this subsection we show that our configurations have exactly $\binom{N-1}{n}$ fully mixed cells, and we deduce that
our systems have exactly $\binom{N-1}{n}$ positive solutions for $t$ small enough. The first result follows from an
upper bound which holds for points on curves whose derivatives form a Chebyshev system.

\begin{proposition}\label{prop:exact}
Let $a_k=\Gamma(u_k)$, $u_0<\dots<u_{N-1}$, where $\Gamma=(\Gamma_1,\dots,\Gamma_n)$ is a curve such that every
nonzero combination of $\Gamma'_1,\dots,\Gamma'_n$ has at most $n-1$ real zeros. Assume that the heights
$H_{rk}=h_r(a_k)$ satisfy $H_{rk}+H_{r'l}<H_{rl}+H_{r'k}$ for $r<r'$ and $k<l$. Then there are at most $\binom{N-1}{n}$ fully mixed cells.
\end{proposition}

\begin{proof}
We first show that the cells are ordered. Let $X$ be the dual point of a fully mixed cell with segments $e_1,\dots,e_n$,
and let $p\in e_r$ and $p'\in e_{r'}$ be endpoints with $r<r'$. Writing $Y_p=\langle a_p,X\rangle$, the minimality
conditions give $H_{rp}+Y_p\le H_{rp'}+Y_{p'}$ and $H_{r'p'}+Y_{p'}\le H_{r'p}+Y_p$. Adding these two inequalities, we
get $H_{rp}+H_{r'p'}\le H_{rp'}+H_{r'p}$, which contradicts the assumption if $p'<p$. Consequently, every endpoint of
$e_r$ is at most every endpoint of $e_{r'}$. In particular, the right endpoint of $e_r$ is at most the left endpoint of
$e_{r'}$, which is smaller than the right endpoint of $e_{r'}$. Thus the right endpoints $j_1<\dots<j_n$ of the segments
form an $n$-subset of $\{1,\dots,N-1\}$.

We now show that $X$ is determined by these right endpoints. Let $X\ne X'$ be dual points of cells with the same right
endpoints, and let $m_r$, $m'_r$ be the left endpoints of their $r$-th segments. Put $q(\tau)=\langle\Gamma(\tau),X-X'\rangle$.
If $m_r=m'_r$, both cells give $q(u_{j_r})=q(u_{m_r})$. If $m_r\ne m'_r$, the strict minimality conditions give
$q(u_{m_r})<q(u_{j_r})<q(u_{m'_r})$. In both cases, $q'$ vanishes on the interval $(u_{\min(m_r,m'_r)},u_{j_r})$.
By the first part of the proof, these $n$ intervals are disjoint. Thus $q'$ is a nonzero combination of
$\Gamma'_1,\dots,\Gamma'_n$ with at least $n$ real zeros, which contradicts the assumption on $\Gamma$.
\end{proof}

Our heights $h_r(a_k)=-y_rk$ satisfy the assumption of Proposition~\ref{prop:exact} since $y_r<y_{r'}$. Moreover, our
points are $a_k=\Gamma(k)$ with $\Gamma(\tau)=(Q_1^{\tau},\dots,Q_n^{\tau})$. The derivatives
$\Gamma'_i(\tau)=\log Q_i\,e^{\tau\log Q_i}$ are positive multiples of exponentials with distinct rates, and thus form a
Chebyshev system. Therefore
these configurations have exactly $\binom{N-1}{n}$ fully mixed cells.

We now deduce that our systems have exactly $\binom{N-1}{n}$ positive solutions, for $t$ small and integer exponents.

\begin{corollary}\label{cor:exactsol}
Let $1<Q_1<\dots<Q_n$ be integers, let $y$ be such that $(\Sigma,y)$ is good, where
$\Sigma=\mathrm{span}(e_{Q_1},\dots,e_{Q_n})$, and let $a_k=(Q_1^{\,k},\dots,Q_n^{\,k})$. Then for
$t>0$ small enough the system
\[
f_r(x)=\sum_{k=0}^{M}(-1)^k\,t^{-y_rk}\,x^{a_k}=0,\qquad r=1,\dots,n,
\]
has exactly $\binom{N-1}{n}$ solutions in $\R^n_{>0}$, and all of them are nondegenerate. Moreover, the system has
exactly $n!\,\mathrm{Vol}(\conv\A)$ solutions in $(\mathbb{C}^*)^n$, all nondegenerate.
\end{corollary}

\begin{proof}
Let $P=\conv(\A)$, where $\A=\{a_0,\dots,a_M\}$. Since the $Q_i$ are integers, the points $a_k$ have integer
coordinates. As in the proof of Theorem~\ref{thm:main}, the matrix $E$ whose columns are the vectors $a_k-a_{k-1}$ has
row span $\Sigma$, so that $(E,y)$ is good and Proposition~\ref{prop:reduction} applies.

We first show that the system has no solutions at infinity, that is, for every nonzero $w\in\R^n$, the system
$f_{1,w}=\dots=f_{n,w}=0$ has no solution in $(\mathbb{C}^*)^n$, where $f_{r,w}$ is the sum of the terms of $f_r$ whose
exponents lie on the face $P_w$ of $P$ on which $\langle w,\cdot\rangle$ is minimal. Let $S$ be the set of indices $k$
such that $a_k\in P_w$. Since $P_w$ lies in an affine hyperplane, Proposition~\ref{prop:exponentTP} gives $|S|\le n$.
With $z_r=t^{-y_r}$, a solution $x$ of the facial system gives a solution $u=(u_k)_{k\in S}$, $u_k=(-1)^kx^{a_k}$, of
the linear system $\sum_{k\in S}z_r^{\,k}u_k=0$, $r=1,\dots,n$. The columns $(z_1^{\,k},\dots,z_n^{\,k})$, $k\in S$, are
linearly independent, since the matrix $(z_r^{\,k})$ is strictly totally positive (see Section~\ref{subsec:systems}) and
$|S|\le n$. Thus $u=0$, which is impossible since $x\in(\mathbb{C}^*)^n$. Note that this holds for every $t\in(0,1)$.

By Bernstein's theorem \cite{Be75}, since there are no solutions at infinity, the system has finitely many solutions
in $(\mathbb{C}^*)^n$, and their number, counted with multiplicity, is equal to the mixed volume
$MV(P,\dots,P)=n!\,\mathrm{Vol}(P)$.

We now show that $n!\,\mathrm{Vol}(P)=\sum_K\det E_K$, where $K$ runs over the $n$-subsets of $\{1,\dots,M\}$. Let
$h'_1,\dots,h'_n$ be generic height functions close to $h_1,\dots,h_n$. Then the mixed subdivision induced by
$(h'_1,\dots,h'_n)$ is fine, its mixed cells are fully mixed, and the sum of their volumes is $MV(P,\dots,P)$
\cite{HS95}. The conditions of Lemma~\ref{lem:dual} are open, so that the $\binom{N-1}{n}$ fully mixed cells
$\tau_K=E_{j_1}+\dots+E_{j_n}$ of Proposition~\ref{prop:reduction} are still cells of this subdivision. Moreover, the
assumption on the heights in Proposition~\ref{prop:exact} is also open, so that there are no other fully mixed cells.
Since the volume of $\tau_K$ is $|\det E_K|=\det E_K$ by Proposition~\ref{prop:exponentTP}, we get
$n!\,\mathrm{Vol}(P)=\sum_K\det E_K$.

We now count the solutions near each cell. Fix $K=\{j_1<\dots<j_n\}$ and let $X=X_K$ be the dual point of the
corresponding cell. As in the proof of Theorem~\ref{thm:viro}, we have
$f_r(t^Xx)/t^{\beta_r}=f^{(K)}_r(x)+r_{r,t}(x)$, where $f^{(K)}_r(x)=\pm\big(x^{a_{j_r-1}}-x^{a_{j_r}}\big)$ and the
coefficients of $r_{r,t}$ tend to $0$ with $t$. The binomial system $f^{(K)}_1=\dots=f^{(K)}_n=0$, that is,
$x^{v_{j_r}}=1$ for $r=1,\dots,n$, has exactly $|\det E_K|=\det E_K$ solutions in $(\mathbb{C}^*)^n$, all
nondegenerate, and exactly one of them, namely $(1,\dots,1)$, lies in $\R^n_{>0}$. By the implicit function theorem,
for $t$ small each of these solutions gives a nondegenerate solution of $f_1(t^Xx)=\dots=f_n(t^Xx)=0$ close to it.
The solution close to $(1,\dots,1)$ is real, by the real implicit function theorem and uniqueness, hence positive.
The other ones are close to points of $(\mathbb{C}^*)^n\setminus\R^n_{>0}$, so they are not positive. As in the proof of
Theorem~\ref{thm:viro}, the solutions obtained from different sets $K$ are different for $t$ small.

Therefore, for $t$ small enough, we get $\sum_K\det E_K=MV(P,\dots,P)$ distinct nondegenerate solutions in
$(\mathbb{C}^*)^n$. Since the total number of solutions counted with multiplicity is $MV(P,\dots,P)$, these are all the
solutions of the system, and exactly $\binom{N-1}{n}$ of them are positive.
\end{proof}

\begin{proof}[Proof of Theorem~\ref{thm:explicit}]
By the proof of Theorem~\ref{thm:main}, there are integers $1<Q_1<\dots<Q_n$ and real numbers $y_1<\dots<y_n$ such that
$(\Sigma,y)$ is good, where $\Sigma=\mathrm{span}(e_{Q_1},\dots,e_{Q_n})$. With $z_r=t^{-y_r}$, the polynomial
$f(x;z_r)$ of Theorem~\ref{thm:explicit} is the polynomial $f_r$ of Corollary~\ref{cor:exactsol}, and the result
follows from Corollary~\ref{cor:exactsol}.
\end{proof}

\section{Comparison with known results}\label{sec:comparison}
In this section we compare Theorem~\ref{thm:main} with the known lower bounds for $\Xi_{n,k}$, mainly those of
Bihan, Santos and Spaenlehauer \cite{BSS}.

We first recall the known results. Descartes' rule of signs gives $\Xi_{1,k}=k+1$, and $\Xi_{n,1}=n+1$ by \cite{B07}.
Moreover, $\Xi_{2,2}\ge7$ by a construction of El~Hilany \cite{EH}, and
$\Xi_{n+n',k+k'}\ge\Xi_{n,k}\,\Xi_{n',k'}$ by \cite[Proposition~2.1]{BSS}. Taking products of systems in one variable, or
of systems supported on circuits, one gets $\Xi_{n,k}\ge(\lfloor k/n\rfloor+1)^n$ and
$\Xi_{n,k}\ge(\lfloor n/k\rfloor+1)^k$, which improve the bound $\Xi_{n,k}\ge\lfloor(n+k)/k\rfloor^k$ of \cite{BRS07}.
The best general lower bounds of \cite{BSS} come from positively decorated subcomplexes of cyclic polytopes and are
expressed with the Delannoy numbers $D_{i,j}=\sum_{\ell}2^\ell\binom{i}{\ell}\binom{j}{\ell}$. Putting
$F_{i,j}=D_{i,j}+D_{i-1,j-1}$, \cite[Theorem~B]{BSS} gives for instance $\Xi_{2i-1,2j}\ge F_{i,j}$ for $i\ge2$
\cite[Corollary~6.9]{BSS} and $\Xi_{2i,2j}\ge\frac{i+1}{i+j+1}F_{i+1,j}$. Finally, $\Xi_{n',k'}\ge\Xi_{n,k}$ if
$n'\ge n$ and $k'\ge k$ \cite[Remark~2.2]{BSS}.

Theorem~\ref{thm:main} gives the exact values $\Xi_{1,k}=k+1$ and $\Xi_{n,1}=n+1$, and it improves all these bounds
except $\Xi_{2,2}\ge7$, even when they are combined using \cite[Proposition~2.1]{BSS}. The following table compares,
for $2\le n,k\le6$, the best lower bound which can be obtained from the results recalled above (first number) with
$\binom{n+k}{n}$ (second number).
\begin{center}
\begin{tabular}{c|ccccc}
\toprule
$n\backslash k$ & $2$ & $3$ & $4$ & $5$ & $6$\\
\midrule
$2$ & $7\ /\ 6$ & $7\ /\ 10$ & $9\ /\ 15$ & $12\ /\ 21$ & $16\ /\ 28$\\
$3$ & $7\ /\ 10$ & $14\ /\ 20$ & $21\ /\ 35$ & $28\ /\ 56$ & $35\ /\ 84$\\
$4$ & $9\ /\ 15$ & $21\ /\ 35$ & $49\ /\ 70$ & $49\ /\ 126$ & $63\ /\ 210$\\
$5$ & $12\ /\ 21$ & $28\ /\ 56$ & $49\ /\ 126$ & $98\ /\ 252$ & $147\ /\ 462$\\
$6$ & $16\ /\ 28$ & $35\ /\ 84$ & $63\ /\ 210$ & $147\ /\ 462$ & $343\ /\ 924$\\
\bottomrule
\end{tabular}
\end{center}
For instance, for $n=k$ the previous lower bounds grow like $7^{n/2}$, while $\binom{2n}{n}$ grows like
$4^n/\sqrt{\pi n}$. For $n=115$ and $k=264$, the example considered in \cite[Remark~7.4]{BSS}, Theorem~B of \cite{BSS}
gives about $4.07\cdot10^{62}$ positive solutions, while $\binom{379}{115}\approx4.67\cdot10^{99}$. For fixed $k$,
Theorem~\ref{thm:main} and the upper bound of \cite{BS07} give
\[
\frac{n^k}{k!}\ \lesssim\ \Xi_{n,k}\ \le\ \frac{e^2+3}{4}\,2^{\binom k2}\,n^k ,
\]
which improves the constant $k^{-k}$ in the lower bound $(\lfloor n/k\rfloor+1)^k$ to $1/k!$.

We now consider the asymptotic rates. For $n,k>0$, let $\xi_{n,k}=\lim_{m\to\infty}\Xi_{nm,km}^{1/(nm+km)}$, which
exists in $[1,+\infty]$ and only depends on $\alpha=n/(n+k)$ by \cite[Theorem~C]{BSS}. By Stirling's formula,
Theorem~\ref{thm:main} gives
\[
\xi_{n,k}\ \ge\ 2^{H(\alpha)}=\frac{1}{\alpha^\alpha(1-\alpha)^{1-\alpha}},\qquad
H(\alpha)=-\alpha\log_2\alpha-(1-\alpha)\log_2(1-\alpha).
\]
In particular $\xi_{1,1}\ge2$, while the previous best bound was $\xi_{1,1}\ge7^{1/4}\approx1.6266$, coming from
$\Xi_{2,2}\ge7$, and Theorem~D of \cite{BSS} gives $\xi_{1,1}\ge(\sqrt2+1)^{1/2}\approx1.5538$. The bound of
\cite[Theorem~D]{BSS} comes from the growth of the numbers $F_{i,j}$. Since $D_{i,j}\le
2^{\min(i,j)}\binom{i+j}{i}\le\binom{i+j}{i}^2\le\binom{2i+2j}{2i}$, the bound $2^{H(\alpha)}$ is at least this bound for
every $\alpha$, and numerically it is much larger:
\begin{center}
\begin{tabular}{lccccc}
\toprule
$\alpha$ & $0.1$ & $0.2$ & $1/3$ & $0.4$ & $0.5$\\
\midrule
\cite[Theorem~D]{BSS} & $1.2148$ & $1.3613$ & $1.4933$ & $1.5319$ & $1.5538$\\
$2^{H(\alpha)}$ & $1.3841$ & $1.6494$ & $1.8899$ & $1.9601$ & $2$\\
\bottomrule
\end{tabular}
\end{center}

Finally, our construction goes beyond the method of \cite{BSS}. In \cite{BSS}, all the equations share the same regular
triangulation, and positive solutions come from positively decorated simplices. It is shown in \cite[Section~8]{BSS}
that the number of such simplices is bounded in terms of the number of facets of a cyclic polytope, which limits the
asymptotic rate obtainable by this method. For $\alpha=\frac12$, this limit is $(3/2)^{1/2}3^{1/4}\approx1.612$, which
is smaller than $2$. Our construction goes further because each equation has its own heights, so that we count mixed
cells and not simplices.

\section*{Acknowledgements}
The author thanks Francisco Santos and S\'ebastien Tavenas for discussions about affine heights in dimension $3$.

\section*{Statement on the use of generative AI}
The construction with affine heights in dimension $2$ (Theorem~\ref{thm:n2}) has been known to the author for a long
time, and the construction with affine heights in dimension $3$ was discussed with colleagues. The main construction
(Section~\ref{sec:general}) came out of a discussion with Claude Opus 5.5 (Anthropic). The author proposed to look for a
recursive proof in the spirit of floor decompositions, and this led, after a long discussion, to the main
construction. The author also used Claude Opus 5.5 to help with the writing, the editing of the \LaTeX{} source and
numerical verifications. The author reviewed and edited the content, simplified some of the proofs,
checked all the proofs, and takes full responsibility for the content of the paper.

\end{document}